\documentclass[11pt]{amsart}

\usepackage{amsmath,amssymb,amsthm}
\usepackage{graphicx}
\usepackage{subfigure}
\usepackage{enumerate}
\usepackage{fullpage}
\usepackage{url}
\usepackage{float}
\usepackage{xspace}
\usepackage[hidelinks]{hyperref}
\usepackage{color}
\usepackage{thmtools, thm-restate}
\usepackage[numbers,sort&compress]{natbib}
\usepackage{booktabs}
\hypersetup{pdftitle={Lower bounds for Borsuk numbers from complex and quaternionic projective caps},
 pdfauthor={Alexey Glazyrin}}

\newcommand{\R}{\mathbb{R}}
\newcommand{\C}{\mathbb{C}}

\newcommand{\F}{\mathbb{F}}
\newcommand{\HH}{\mathbb{H}}
\newcommand{\PP}{\mathbb{P}}
\newcommand{\Sph}{\mathbb{S}}
\newtheorem{theorem}{Theorem}

\newtheorem{cor}{Corollary}
\newtheorem{lem}{Lemma}

\title[Lower bounds for Borsuk numbers from projective caps]{Lower bounds for Borsuk numbers from\\ complex and quaternionic projective caps}

\author{Alexey Glazyrin}

\address{Alexey Glazyrin, School of Mathematical \& Statistical Sciences, The University of Texas Rio Grande Valley, Brownsville, TX 78520, USA}
\email{alexey.glazyrin@utrgv.edu}

\date{}

\begin{document}
\raggedbottom

\begin{abstract}
In this note, we use the cap theorems for complex and quaternionic projective spaces to find lower bounds for Borsuk numbers $b(d)$. In particular, for any $n\geq 3$,
\[
 b(n^2-1)\geq 2^{n-1}+1,\qquad
 b(2n^2-n-1)\geq \left\lfloor\frac{4^{n-1}}{n}\right\rfloor+1.
\]
As a consequence, we get
\[
 \liminf_{d\to\infty} b(d)^{1/\sqrt d}\geq 2^{\sqrt{2}}.
\]
\end{abstract}
\maketitle

\section{Introduction}\label{sect:intro}

For a bounded set $X\subset\R^d$ of positive diameter, denote by $b(X)$ the minimal number of sets of strictly smaller diameter sufficient to cover $X$. By the Borsuk number $b(d)$ we mean the maximum of $b(X)$ over all such sets. Considering the vertices of a regular simplex we get $b(d)\geq d+1$.

In 1933, Borsuk \cite{Borsuk} asked whether $b(d)=d+1$ and proved this for $d=2$. For $d=3$, a proof was sketched by Perkal \cite{Perkal} and given in full by Eggleston \cite{Eggleston}. Kahn and Kalai \cite{KK} disproved the Borsuk conjecture in 1993 for $d=1325$ and all $d\geq 2015$ (see also \cite{Jenrich}). The dimension of the smallest known counterexample was then reduced to $946$ \cite{Nilli}, $561$ \cite{Raig97}, $560$ \cite{Weissbach}, $323$ \cite{Hinrichs}, $321$ \cite{Pikhurko}, $298$ \cite{HR}, $65$ \cite{Bondarenko}, $64$ \cite{JB} and $63$ \cite{Grinsztajn}.

All these counterexamples are finite. The smallest dimension in which the conjecture is known to be false is $9$. The example of OpenAI \cite{OpenAI} consists of all orthogonal projections onto lines in $\R^4$. Denote by $b_{\rm fin}(d)$ the maximum of $b(X)$ taken over finite sets $X\subset\R^d$. It is not known whether $b_{\rm fin}(d)=b(d)$ for all $d$ \cite[Problem~2.2]{Kalai} (see also \cite{Kalai26}).

For early upper bounds, see \cite{Lenz,Danzer,Lassak}. By the covering bound of Rogers \cite{Rogers}, $\limsup_{d\to\infty} b(d)^{1/d}\leq\sqrt{2}$. This bound was improved to $\sqrt{3/2}$ in \cite{Schramm,BL} and to $\sqrt{9536/6375}=1.223046\ldots$ in \cite{Prymak}. The AI-originated text \cite{Prymak2} reported the upper bound below $1.166374$.

Kahn and Kalai \cite{KK} showed that $b_{\rm fin}(d)\geq 1.2^{\sqrt d}$ for all sufficiently large $d$. Raigorodskii \cite{Raig99} improved the base of this bound to $(2/\sqrt{3})^{\sqrt{2}}=1.2255\ldots$. The best asymptotic lower bounds for finite sets that we are aware of are due to Akhiiarov, Koshelev, Kupavskii and Raigorodskii \cite[Section~5.1]{AKKR}. They showed that
\[
 \liminf_{d\to\infty} b_{\rm fin}(d)^{1/\sqrt d}\geq 1.37,\qquad
 \limsup_{d\to\infty} b_{\rm fin}(d)^{1/\sqrt d}\geq 1.3839.
\]

The main result of this note is the following theorem.
\begin{theorem}\label{thm:main}
For any integers $n\geq 3$ and $k\geq 0$,
\begin{equation}\label{eq:main}
 b(n^2+k-1)\geq 2^{n-1}+k+1,\qquad
 b(2n^2-n+k-1)\geq \left\lfloor\frac{4^{n-1}}{n}\right\rfloor+k+1.
\end{equation}
In particular,
\begin{equation}\label{eq:asym}
 \liminf_{d\to\infty} b(d)^{1/\sqrt d}\geq 2^{\sqrt{2}}.
\end{equation}
\end{theorem}

Consider the set of all orthogonal projections onto lines in $\R^n$. The matrices of these projections are symmetric and have trace $1$, so they belong to an affine subspace of dimension $n(n+1)/2-1$. For unit vectors $x,y$, the square of the Euclidean distance between the corresponding projections $xx^t$ and $yy^t$ is $2(1-\langle x,y\rangle^2)$. Hence the diameter is attained exactly for pairs of orthogonal lines. As was pointed out by Kalai \cite[Sections~2.3--2.4]{Kalai}, this observation allows one to use the double cap conjecture for finding lower bounds on Borsuk numbers. The conjecture was recently proven in \cite{IGPBF} and the corresponding bound is $\liminf_{d\to\infty} b(d)^{1/\sqrt d}\geq 2^{1/\sqrt{2}}$.

In this note, we consider the analogous problem for complex and quaternionic projective spaces and use spherical harmonics to map these spaces into Euclidean spaces. We note that our examples are infinite sets so the proof of Theorem~\ref{thm:main} does not yield analogous bounds for $b_{\rm fin}(d)$.

\section{From caps in projective spaces to Borsuk numbers}\label{sect:projective}

Let $n\geq 3$. For $\F=\R,\C,\HH$, denote by $\beta$ the dimension of $\F$ over $\R$. By $\F\PP^{n-1}$ we mean the set of lines in $\F^n$ passing through the origin. We identify each line with a unit vector on this line. In other words, $x$ and $xq$ determine the same point of $\F\PP^{n-1}$ for any $q\in\F$, $|q|=1$. Note that in the quaternionic case it is important to multiply $x$ by $q$ on the right. For the standard Hermitian product $\langle x,y\rangle=\sum_{i=1}^n\overline{x_i}y_i$ we have $\langle xp,yq\rangle=\bar p\langle x,y\rangle q$, so $|\langle x,y\rangle|$ does not depend on the choice of representatives.

Denote by $\Omega_{\F}(n)$ the family of all measurable sets in $\F\PP^{n-1}$ without pairs of orthogonal lines. We are interested in finding
\[
 \alpha_{\F}(n)=\sup\limits_{X\in\Omega_{\F}(n)}\sigma_{\F}(X),
\]
where $\sigma_{\F}$ is the measure on $\F\PP^{n-1}$ induced by the uniform probability measure on $\Sph^{\beta n-1}$.

For $\F=\R$, this is equivalent to the problem of Witsenhausen \cite{Witsenhausen} for $\Sph^{n-1}$. Indeed, if $X\subset\Sph^{n-1}$ does not contain a pair of orthogonal vectors then $X\cup(-X)$ does not contain such a pair either. It was conjectured that the maximal measure is attained for the union of two opposite open spherical caps of angular radius $\pi/4$ (the double cap conjecture, see \cite[Conjecture~2.8]{Kalai}). Montina \cite[Conjecture~2]{Montina} formulated the analogous conjecture for the complex case.

The following theorem was proven in the real case by Ibiapina et al. \cite{IGPBF}. For $\C$ and $\HH$ we apply the result of Nowicki and Eve \cite{NM} on Grassmannians to the case of one-dimensional subspaces (see also \cite[Theorem~3]{NMC} for $\C$).

\begin{theorem}[{\cite[Corollary~4.2]{IGPBF}, \cite[Corollary~12]{NM}}]\label{thm:cap}
For $\F=\R,\C,\HH$, $n\geq 3$ and any $z\in\F\PP^{n-1}$, $\alpha_{\F}(n)$ is equal to the measure of the cap
\[
 C_z=\{x\in\F\PP^{n-1}:|\langle x,z\rangle|^2>1/2\}.
\]
\end{theorem}

The measures of the caps can be calculated explicitly. Denote by $I_x(a,b)$ the regularized incomplete beta function.
\begin{cor}\label{cor:meas}
For any $n\geq 3$,
\[
 \alpha_{\R}(n)=I_{1/2}\left(\frac{n-1}{2},\frac12\right),\qquad
 \alpha_{\C}(n)=2^{1-n},\qquad
 \alpha_{\HH}(n)=n4^{1-n}.
\]
\end{cor}
\begin{proof}
Without loss of generality we may assume $z=(1,0,\ldots,0)$. Then $|\langle x,z\rangle|^2$ is the sum of squares of the first $\beta$ real coordinates of $x\in\Sph^{\beta n-1}$. Taking $x$ to be a normalized standard Gaussian vector in $\R^{\beta n}$ we see that this sum has the beta distribution with parameters $\beta/2$ and $\beta(n-1)/2$. Therefore, $\alpha_{\F}(n)=I_{1/2}(\beta(n-1)/2,\beta/2)$. For $\F=\C$ and $\F=\HH$, respectively, we get
\[
 (n-1)\int_0^{1/2}t^{n-2}\,dt=2^{1-n},\qquad
 (2n-2)(2n-1)\int_0^{1/2}t^{2n-3}(1-t)\,dt=n4^{1-n}.\qedhere
\]
\end{proof}

Denote by $c_{\F}(n)$ the minimal number of closed sets from $\Omega_{\F}(n)$ sufficient to cover $\F\PP^{n-1}$.

\begin{cor}\label{cor:nonorth}
For $\F=\R,\C,\HH$, $c_{\F}(n)>1/\alpha_{\F}(n)$. In particular,
\[
 c_{\R}(n)>\frac{1}{I_{1/2}((n-1)/2,1/2)},\qquad
 c_{\C}(n)\geq 2^{n-1}+1,\qquad
 c_{\HH}(n)\geq\left\lfloor\frac{4^{n-1}}n\right\rfloor+1.
\]
\end{cor}
\begin{proof}
Let $X$ be a non-empty closed set from $\Omega_{\F}(n)$. The minimum of $|\langle x,y\rangle|$ over all $x,y\in X$ is positive by compactness. Hence, for a sufficiently small $\varepsilon>0$, the $\varepsilon$-neighborhood of $X$ also belongs to $\Omega_{\F}(n)$. Since $\F\PP^{n-1}$ is connected and $X\ne\F\PP^{n-1}$, this neighborhood contains a non-empty open set disjoint from $X$. Any such set has positive measure, so $\sigma_{\F}(X)<\alpha_{\F}(n)$. Summing these inequalities for all sets of a minimal covering we get $1<c_{\F}(n)\alpha_{\F}(n)$.
\end{proof}

Now we turn to the Borsuk problem. We want to map $\F\PP^{n-1}$ into a Euclidean space so that pairs of orthogonal lines correspond to pairs of points at the maximal distance from each other.

Let $N=\beta n$, $G=\{q\in\F:|q|=1\}$. Consider the space of real spherical harmonics $\phi$ of degree $2$ on $\Sph^{N-1}$ satisfying $\phi(xq)=\phi(x)$ for all $q\in G$. These functions can also be considered as harmonics of degree $1$ on $\F\PP^{n-1}$. Denote by $\phi_1,\ldots,\phi_H$ an orthonormal basis of this space with respect to $\sigma_{\F}$.

We will find $H$ and the scalar products of vectors $(\phi_1(x),\ldots,\phi_H(x))$ simultaneously. Complete this basis to an orthonormal basis $\phi_1,\ldots,\phi_M$ of all real spherical harmonics of degree $2$ on $\Sph^{N-1}$ with respect to the uniform probability measure. By the addition formula for spherical harmonics \cite[Theorem~5.38]{ABR},
\[
 \sum\limits_{i=1}^M\phi_i(x)\phi_i(y)
 =\frac{N+2}{2}\left(N(\operatorname{Re}\langle x,y\rangle)^2-1\right).
\]
Substitute $yq$ for $y$ in this equality and average over all $q\in G$ with respect to the normalized Haar measure. For $i\leq H$, $\phi_i(yq)=\phi_i(y)$. For $i>H$, the average of $\phi_i(yq)$ is $0$. Indeed, the mapping $y\mapsto yq$ is orthogonal, so the average is again a spherical harmonic of degree $2$. It is invariant under the action of $G$ and, at the same time, orthogonal to all $\phi_j$, $j\leq H$, since both $\phi_j$ and the measure on the sphere are invariant under this action.

For a fixed $u\in\F$, $uq$ is uniformly distributed on the sphere of radius $|u|$ in $\R^\beta$, so the average of $(\operatorname{Re}(uq))^2$ is $|u|^2/\beta$. Taking $u=\langle x,y\rangle$ we get
\[
 \sum\limits_{i=1}^H\phi_i(x)\phi_i(y)
 =\frac{\beta n+2}{2}\left(n|\langle x,y\rangle|^2-1\right).
\]
Taking $x=y$ and integrating both sides with respect to $\sigma_{\F}$ we obtain
\[
 H=h_{\F}(n)=\frac{(n-1)(\beta n+2)}{2}
 =\begin{cases}
 n(n+1)/2-1,&\F=\R,\\
 n^2-1,&\F=\C,\\
 2n^2-n-1,&\F=\HH.
 \end{cases}
\]
Since $\sum_{i=1}^H\phi_i^2(x)=H$ for any $x$, we can define a mapping $\Phi:\F\PP^{n-1}\to\Sph^{H-1}$ by
\[
 \Phi(x)=\frac{1}{\sqrt H}(\phi_1(x),\ldots,\phi_H(x)).
\]
Then for any $x,y\in\F\PP^{n-1}$,
\begin{equation}\label{eq:addition}
 \langle\Phi(x),\Phi(y)\rangle
 =\frac{n|\langle x,y\rangle|^2-1}{n-1}
 =\frac{P_1^{(a,b)}(2|\langle x,y\rangle|^2-1)}{P_1^{(a,b)}(1)}.
\end{equation}
Here $P_1^{(a,b)}(t)=\frac12(a-b+(a+b+2)t)$ is the Jacobi polynomial with $a=\beta(n-1)/2-1$, $b=\beta/2-1$ (see \cite[Table~2 and Theorem~2.8]{ADGMS} for the general addition formula).

\begin{lem}\label{lem:map}
For any $n\geq 3$, $b(\Phi(\F\PP^{n-1}))\geq c_{\F}(n)$.
\end{lem}
\begin{proof}
By~\eqref{eq:addition},
\[
 \|\Phi(x)-\Phi(y)\|^2=\frac{2n}{n-1}(1-|\langle x,y\rangle|^2).
\]
Hence the diameter of $\Phi(\F\PP^{n-1})$ is $\sqrt{2n/(n-1)}$ and is attained exactly for pairs of points corresponding to orthogonal lines.

Consider a covering of $\Phi(\F\PP^{n-1})$ by sets of smaller diameter. Taking closures of these sets we do not change their diameters. Then the preimages of the closures under $\Phi$ form a covering of $\F\PP^{n-1}$ by closed sets without pairs of orthogonal lines.
\end{proof}

\begin{proof}[Proof of Theorem~\ref{thm:main}]
For $k=0$, both inequalities in~\eqref{eq:main} follow immediately from Lemma~\ref{lem:map} and Corollary~\ref{cor:nonorth} applied to $\C\PP^{n-1}$ and $\HH\PP^{n-1}$, respectively.

For the induction step, let $X$ be a set of diameter $D>\sqrt{2}$ on the unit sphere in $\R^m$. Consider $\R^m$ as the hyperplane in $\R^{m+1}$ with the last coordinate equal to $0$. We can add to $X$ a point at distance $D$ from all points of $X$, namely, $y=(0,\ldots,0,z)$, where $z=\sqrt{D^2-1}$.

Then the diameter of $X'=X\cup\{y\}$ is $D$ and $b(X')=b(X)+1$ since any set of smaller diameter containing $y$ cannot contain a point of $X$. In order to repeat the construction it is sufficient to show that $X'$ lies on a sphere of radius $R$ such that $D/R>\sqrt{2}$. Indeed, the sphere with center $(0,\ldots,0,(z^2-1)/(2z))$ and radius $R=(z^2+1)/(2z)$ contains $X'$ and
\[
 \frac{D^2}{R^2}=4\left(1-\frac{1}{D^2}\right)>2.
\]
Translating and scaling $X'$ we get a set on the unit sphere in $\R^{m+1}$ satisfying the same condition on the diameter. Starting with $\Phi(\F\PP^{n-1})$ of diameter $\sqrt{2n/(n-1)}$ we get~\eqref{eq:main} by induction.

For a given $d\geq 14$, choose the largest $n$ such that $2n^2-n-1\leq d$ and take $k=d-(2n^2-n-1)$. Then $n=\lfloor(1+\sqrt{8d+9})/4\rfloor$ and, by the second inequality in~\eqref{eq:main},
\[
 \log_2 b(d)>2n-2-\log_2 n=\sqrt{2d}-\frac12\log_2 d+O(1),
\]
which implies~\eqref{eq:asym}.
\end{proof}

\begin{samepage}
Below we give several lower bounds for Borsuk numbers obtained from Theorem~\ref{thm:main}. For each dimension $d$ and each field, we maximize the corresponding bound in (\ref{eq:main}) over all admissible $n$. For instance, when $44\leq d<65$, the quaternionic bound is $b(d)\geq 52+(d-44)=d+8$. A direct comparison shows that the real projective bound never improves on the best of the complex, quaternionic, and trivial bounds. We therefore omit it from the table.

\vspace{3pt}
\begin{center}
\begin{tabular}{|lrrrrrrrr|}
\hline
Ambient dimension $d$ & 44 & 48 & 54 & 63 & 65 & 77 & 80 & 90\\
\hline
Complex bound & 42 & 65 & 71 & 129 & 131 & 143 & 257 & 267\\
Quaternionic bound & 52 & 56 & 62 & 71 & 171 & 183 & 186 & 586\\
\hline
\end{tabular}
\end{center}
\end{samepage}

\section{A note on related work}

The results of this note were obtained at the beginning of November 2026. The author asked ChatGPT Astra whether the main method of \cite{IGPBF} could be used for complex and quaternionic projective spaces. The answer was affirmative, but the author decided to postpone making the results public until he had a better understanding of the proofs of the cap theorems.

In the meantime, both cap theorems became publicly available \cite{NMC,NM} and the asymptotic lower bound~\eqref{eq:asym} for Borsuk numbers was independently obtained by Korsky \cite{Korsky}. It seems there is no point in postponing this note any longer.

\section{Acknowledgments}

Alexey Glazyrin was partially supported by the NSF grant DMS-2349063 and the Simons Foundation's Travel Support for Mathematicians program.

\section{AI statement}

ChatGPT Astra assisted the author in searching the literature, drafting the text, and checking the arguments. The ideas of this note and the main arguments are due to the author. The author takes full responsibility for the contents of this paper.

\end{document}